\documentclass[reqno, 11pt]{amsart}

\usepackage[text={155mm,235mm},centering]{geometry}
\usepackage{enumitem}
\input diagxy
\input xy

\usepackage[active]{srcltx} 
\usepackage{amssymb}
\usepackage[mathscr]{eucal}
\usepackage[all]{xy}
\usepackage{mathrsfs}
\usepackage{xypic}
\usepackage{amsfonts}
\usepackage{amsmath}
\usepackage{amsthm,bm}
\usepackage{amssymb,tikz-cd}
\usepackage{latexsym}
\usepackage{tabularx}
\usepackage{graphicx}
\usepackage{pict2e}
\usepackage[pagebackref]{hyperref}
\usepackage{tikz}
\usepackage{textcomp}
\usepackage[scr=rsfs]{mathalfa}
\definecolor{ceruleanblue}{rgb}{0.16, 0.32, 0.75}
\hypersetup{colorlinks=true,allcolors=ceruleanblue}
\usepackage[right]{lineno}
\usepackage{todonotes}
\usepackage[nameinlink,capitalize]{cleveref}

\theoremstyle{plain}
\newtheorem{theo}{Theorem}[section]
\newtheorem{prop}[theo]{Proposition}
\newtheorem{lemm}[theo]{Lemma}
\newtheorem{coro}[theo]{Corollary}

\newtheorem{quest}[theo]{Question}
\newtheorem{defi-prop}[theo]{Definition-Proposition}
\theoremstyle{definition}

\newtheorem{rema}[theo]{Remark}
\newtheorem{defi}[theo]{Definition}
\newtheorem{exam}[theo]{Example}

\numberwithin{equation}{section}

\allowdisplaybreaks

\begin{document}

\title[Rigidity]{On biholomorphic and bimeromorphic rigidities of compact complex manifolds}

\author{Sheng Rao}
\address{School of Mathematics and statistics, Wuhan  University, Wuhan 430072, China}
\email{likeanyone@whu.edu.cn}

\author{Kai Wang}
\address{School of Mathematics and statistics, Wuhan  University, Wuhan 430072, China}
\email{kaiwang@whu.edu.cn}
\thanks{The authors are partially supported by NSFC (Grant No. 12271412, W2441003, 12671107) and Hubei Provincial Innovation Research Group Project (Grant No. 2025AFA044).}


\date{\today}


\begin{abstract}
Inspired by the works of M.-L. Li--X.-L. Liu and Fujiki, we use the continuity property of the Hodge filtration and the relative Barlet cycle space theory to prove that the locus of a fixed non-ruled K\"ahler manifold is at most a countable union of analytic subsets of the base.  For a smooth family with non-ruled Fujiki fibers, if it is trivial at one point, then all fibers are biholomorphic to each other. Finally, in a smooth Fujiki family over unit disk, if uncountably many fibers are bimeromorphic to a fixed non-uniruled manifold, then all fibers are bimeromorphic to each other.
  
\end{abstract}

\maketitle

\tableofcontents
\section{Introduction}
Throughout this paper, let $\Delta$ be the unit disk in $\mathbb C$ centered at $0$, or a smaller disk centered at $0$, with coordinate $t$. We call a proper submersion morphism $\pi:\mathcal{X}\to S$ with compact complex $n$-dimensional manifolds as fibers a \emph{smooth family} over a connected complex manifold, and write $X_t:=\pi^{-1}(t)$. A compact complex manifold \(F\) is \emph{globally rigid}  (resp. \emph{locally rigid}) if, for every smooth family $$\pi\colon\mathcal X\to\Delta$$ with \(X_0\cong F\), one has \(X_t\cong F\) for every $t\in\Delta$ (resp. for every $t$ in some open neighborhood $U\subset \Delta$ of $0$). A compact complex manifold $F$ is called \emph{globally non-deformable} if for any smooth family $\pi:\mathcal{X}\to \Delta$ satisfying $X_t\cong F$ for $t\ne 0$, then $X_0\cong F$. Obviously, rigidity implies the global non-deformability. 

Rigidity of compact complex manifolds is a central topic in deformation theory. It is well-known that Hirzebruch surfaces are not globally non-deformable.Y.-T. Siu \cite{Si89,Si92} proved the global rigidity for complex projective space, J. Hwang \cite{Hw95} proved the global non-deformability for the complex hyperquadric, Hwang and N. Mok \cite{HM98, HM02, HM05} obtained the global non-deformability for rational homogeneous spaces \(S\) with second Betti number \(b_2(S) = 1\), under the assumption that the morphism \(\pi\) is K\"ahler. M.-L. Li \cite{Li22, Li26}, M.-L. Li--X.-L Liu \cite{LL24} and M.-L. Li--the authors \cite{LRW25} provided some results on global non-deformability under K\"ahler morphism and  some positivities of the canonical bundles.

So it is natural to ask the following question:
\begin{quest}\label{non-defomation question}
Suppose that all the fibers \(\mathcal{X}_t\) with \(t \in \Delta^* = \Delta \setminus \{0\}\) are biholomorphic (or bimeromorphic) to a given compact complex manifold \(F\). When is the central fiber \(X_0\) also biholomorphic (or bimeromorphic) to \(F\)?
\end{quest}

M.-L. Li--X.-L Liu and M.-L. Li--the authors answer Question \ref{non-defomation question} more generally under K\"ahler morphism and $F$ being projective manifold with semi-ample canonical line bundle.
\begin{theo}[{\cite[Theorem 1.2]{LL24}, \cite[Theorem 1.5]{LRW25}}] \label{projective semi-ample}
Let \(\pi: X \to \Delta\) be a smooth K\"ahler family. Then the locus in $\Delta$ over which the fibers are biholomorphic to a fixed projective manifold with semiample canonical line bundle is a discrete subset or the whole $\Delta$. 
\end{theo}

Then, M.-L. Li proves a more general rigidity for non-uniruled K\"ahler manifolds. Li uses the variation of Hodge structures and the moduli space of polarized non-uniruled K\"ahler manifolds to prove that the local rigidity of a non-uniruled K\"ahler manifold implies its global rigidity.
\begin{theo}[{\cite[Theorem 1.3]{Li26}}] \label{non-uniruled Kahler}
 Let \(\pi: \mathcal{X} \to \Delta\) be a smooth family of compact K\"ahler manifolds. Suppose that the family is locally trivial at a point \(t_0 \in \Delta\). Then \({X}_t \cong {X}_{t_0}\) for all \(t \in \Delta\), provided that \({X}_{t_0}\) is a non-uniruled K\"ahler manifold.
\end{theo}

Recall that  a smooth family is \emph{locally trivial} at a point $t_0\in \Delta$ if there exists a small neighborhood \(V_{t_0}\) of \(t_0 \in \Delta\) such that \(\pi^{-1}(V_{t_0}) \cong {X}_{t_0} \times V_{t_0}\). By Fischer--Grauert's Theorem \cite{FG65}, $\pi$ is locally trivial at $t_0$ if and only if there is a neighborhood $U$ of $t_0$ satisfying $X_t\cong X_{t_0}$ for any $t\in U$.
The key to the proofs of Theorems \ref{projective semi-ample} and \ref{non-uniruled Kahler} is to construct the polarization and obtain the holomorphic morphism of the base to the moduli space.

In this paper, inspired by the works of \cite{LL24,Li26,Fu81a}, we apply the continuity property of the Hodge filtration and the relative Barlet cycle space theory, to prove that the locus of a fixed non-ruled K\"ahler manifold is at most the countable union of analytic subsets of the base. This result can be regarded a slight generalization of Theorem \ref{non-uniruled Kahler}. 

\begin{theo}[{=Theorem \ref{analytic locus}}]\label{Kahler non-ruled locus}
Let $\pi:\mathcal{X}\to S$ be a  smooth family of compact K\"ahler manifolds over a simply connected manifold. Assume that $F$ is a non-ruled K\"ahler manifold. Then the biholomorphic locus $\{t\in S :X_t\cong F\}$ is at most a countable union of analytic subsets of $S$. In particular, if $X_t \cong F$ for any $t\ne0$, then $X_0\cong F$.
\end{theo}
Notice that the canonical bundle of a smooth non-ruled projective variety
need not be pseudo-effective. In fact, it can even be anti-ample.
To see this, let \(X\subset\mathbb{P}^4\) be a smooth quartic
threefold over \(\mathbb{C}\). By V. Iskovskikh--Y. Manin
\cite[Corollary~\textup{(b)} to the Main Theorem, p.~141]{IM71},
the group \(\operatorname{Bir}(X)\) is finite. Hence \(X\) is
non-ruled, since otherwise \(\operatorname{Bir}(X)\) would contain
a subgroup isomorphic to \(\operatorname{PGL}_2(\mathbb{C})\).
On the other hand, the adjunction formula gives
\(K_X\simeq\mathcal{O}_X(-1)\). 

Moreover, we prove one more generalization of Theorem \ref{non-uniruled Kahler}. 
\begin{theo}[{=Theorem \ref{Fujiki locus}}]\label{Fujiki non-ruled locus}
Let $\pi:\mathcal{X}\to \Delta$ be a smooth family. If $\pi$ is locally trivial at a point $s_0\in \Delta$, then $\pi$ is locally trivial on a Zariski dense open neighborhood of any $s\in \Delta$ provided that $X_{s}$ is a non-ruled manifold in the Fujiki class $\mathcal{C}$.
\end{theo}

In fact, we apply H. Schuster's local triviality Theorem \ref{loc rigid and globally rigid}, which resorts to the local deformation invariance of $h^{0}(X_s,\Theta_{X_s})$. 
Here $\Theta_{X_s}$ denotes the holomorphic tangent sheaf of ${X_s}$ and we will use Kuranishi deformation theory and compact group equivalence.  
\begin{theo}[{=Theorem \ref{torus invariance}}]\label{constant dim of tangent sheaf}
Assume that the identity component of automorphism group $\text{Aut}_0(X_0)$ is a complex torus of the central fiber. Then after shrinking \(\Delta\),
$$
\dim H^0(X_s,\Theta_{X_s})
=
\dim H^0(X_0,\Theta_{X_0})\,
$$
for any $s\in \Delta$.
\end{theo}

Finally, we prove that the bimeromorphic locus of a non-uniruled compact complex manifold in a smooth Fujiki family by the fiberwise bimeromorphism criterion developed by J. Chen--Rao--I.-H Tsai in \cite{CRT25} (based on Barlet cycle space theory). 
\begin{theo}[{=Theorem \ref{specialization bimeromorphic}}]\label{bimeoremorphic non-uniruled Fujiki}
Let $\pi:\mathcal{X}\rightarrow \Delta$ be a smooth Fujiki family and fix a non-uniruled compact complex manifold $F$. Then the bimeromorphic locus $$\{t\in \Delta:X_t\ \text{is bimeromorphic to}\ F\}$$ is $\Delta$ or at most countable. In particular, if $X_t$ is bimeromorphic to $F$ for $t\ne 0$, then $X_0$ is also bimeromorphic to $F$.
\end{theo}

The remainder of the paper is organized as follows. Section \ref{sec-2} presents the preliminaries: we recall the basics on the Barlet cycle space theory, uniruled and ruled complex spaces and their characterizations. In Section \ref{section3}, we characterize the biholomorphic locus of a fixed non-ruled K\"ahler manifold, and prove the local deformation invariance of $h^0(X_s,\Theta_{X_s})$ and local triviality of a non-ruled manifold in the Fujiki class $\mathcal{C}$, while in Section \ref{section4}, we prove that the bimeromorphic locus of a fixed non-uniruled compact complex manifold in a smooth Fujiki family is countable or $\Delta$.

\textbf{Acknowledgements} The authors would like to express their sincere gratitude to Professor Mu-Lin Li for many useful discussions and collaborations in deformation theory, from which this paper grew. They are very grateful to Dr. Jian Chen for his help in fiberwise bimeromorphism and Barlet cycle space theory.

\section{Preliminaries: Barlet cycle spaces, uniruledness and ruledness}\label{sec-2}
In this section, we recall the basics about Barlet cycle spaces, uniruled complex spaces and ruled complex spaces.
\subsection{Barlet cycle spaces}
We first provide some background on the relative Barlet cycle space theory, and we refer the reader to \cite{Ba75,Ma04,BM19,BM25,Fu78/79} and \cite[Sections 2 and 3]{CP94}  or \cite{Ko96} on Chow variety theory over a field of characteristic zero for more details.

Let \( X \) be a complex space and \( k \in \mathbb{N} \) an integer. A \textit{(compact) \( k\)-cycle} of \( X \) is a finite linear combination
\[
Z = \sum_{i \in I} k_i Z_i
\]
where the \( Z_i \)'s are \( k \)-dimensional compact irreducible analytic subsets of \( X \) which are pairwise distinct. The set of all \( k \)-cycles of \( X \) is denoted by \( \mathcal{C}_k(X) \), and the set of all cycles of \( X \) is the union of all \( \mathcal{C}_k(X) \) for \( k \in \mathbb{N} \), denoted by \( \mathcal{C}(X) \). D. Barlet introduced a reduced analytic structure on \( \mathcal{C}(X) \). We then call \( \mathcal{C}(X) \) the \textit{Barlet cycle space or cycle space} of \( X \). Note that \( \mathcal{C}(X) \) is countable at infinity if so is \( X \). In particular, for the total space \( X \) of any family in the present paper, \( \mathcal{C}(X) \) has at most countably many irreducible components. Additionally, all the reduced and irreducible cycles of \( X \) form an analytic Zariski open subset \( \mathcal{C}^*(X) \) of \( \mathcal{C}(X) \) (e. g., \cite[Proposition 4.7.2]{BM19}). For any subset \( W \) of a cycle space, we write \( W \cap \mathcal{C}^* \) to denote the set of reduced and irreducible cycles in \( W \).

From a functorial perspective, \( \mathcal{C}_k(X) \) is a reduced complex space that represents a contravariant functor $F^{k}_{X}$
from the category of reduced complex spaces to the category of sets, associating to each reduced complex space \( S \) the set of analytic families of \( k \)-cycles of \( X \) parametrized by \( S \) (e.g., \cite[Corollary 5.8.2.6]{BM25}, \cite[Section 2.6]{CP94}). In particular, a morphism \( f \in \text{Hom}(S, \mathcal{C}_k(X)) \) from \( S \) to \( \mathcal{C}_k(X) \) corresponds to such an analytic family (e.g., \cite[Section 4.6.1]{BM19}). As a result, every such \( f \) induces an analytic subset of \( X \times S \) that is proper over \( S \).

\begin{lemm}[{\cite[Lemma 3.1]{Fu78/79}}]\label{cycle space}
Let \( S \) be a reduced (the non-reduced case can also be treated, via the reduction map) complex analytic space and \( f : S \to \mathcal{C}_k(X) \) a holomorphic map. Then
\[
X_S := \{ (x, s) \in X \times S : x \in |f(s)| \}
\] 
is an analytic subset of \( X \times S \) and the morphism \( X_S \to S \) induced by the natural projection \( X \times S \to S \) is proper, where \( |f(s)| \) is the support of the cycle \( f(s) \).
\end{lemm}

Following Barlet's cycle theory \cite{Ba75} in the absolute setting, Fujiki \cite[Section 3.2]{Fu78/79}, investigated the relative \( k \)-cycle space \( \mathcal{C}_k(X/S) \) for a proper holomorphic map \( f : X \to S \) of complex analytic spaces. Set-theoretically, \( \mathcal{C}_k(X/S) \) is the subset of \( \mathcal{C}_k(X) \) consisting of those \( n \)-cycles of \( X \) whose support is contained in one fiber of \( X \to S \). Moreover, \( \mathcal{C}_k(X/S) \) is an analytic subset of \( \mathcal{C}_k(X) \) (e.g., \cite[p. 493, Theorem 4.8.4]{BM19}) and \( \mathcal{C}_k(X/S) \) is equipped with the reduced structure. Furthermore, the natural map
\[
\omega : \mathcal{C}_k(X/S) \to S
\]
is holomorphic.

Recall from \cite[Lemma 4.2.10]{BM19}, that for any open subset \( U \subseteq S \) of \( S \), the natural inclusion \( \mathcal{C}_k(f^{-1}(U)) \to \mathcal{C}_k(X) \) induces a homeomorphism of \( \mathcal{C}_k(f^{-1}(U)) \) onto the open set
$$\{Z \in \mathcal{C}_k(X) : |Z| \subset f^{-1}(U)\}.$$

Note that \( \mathcal{C}(X/S) \) carries the subspace topology induced from \( \mathcal{C}(X) \) (e.g., \cite[Section 3.2]{Fu78/79}). Then the restriction of the above homeomorphism induces a homeomorphism from \( \mathcal{C}_k(f^{-1}(U)/U) \) to the open subset
\[
\omega^{-1}(U) := \mathcal{C}_k(X/S) \times_S U
\]
of \( \mathcal{C}_k(X/S) \).

Functorially \cite[Proposition 3.2]{Fu78/79}, the relative \( k \)-cycle space \( \mathcal{C}_k(X/S) \) is an object in the category \( (\mathcal{A}_{n\text{red}} / S) \) of reduced complex spaces over \( S \) that represents a contravariant functor \( F_{S,k} : (\mathcal{A}_{n\text{red}} / S) \to (\text{Sets}) \). This functor is defined by
\[
F_{S,k}(T) := \{\text{the set of analytic families of compact } k\text{-cycles of } X/S \text{ parametrized by } T\}.
\]
Note that for any reduced complex space \( T \) over \( S \) with the structure morphism \( \alpha : T \to S \), an analytic family of compact \( k \)-cycles of \( X/S \) parametrized by \( T \) means an analytic family of compact \( n \)-cycles \( \{A_t\}_{t \in T} \) of \( X \) parametrized by \( T \) such that for any \( t \in T \), \( f(|A_t|) = \alpha(t) \).

Let \(\mathrm{Isom}_S(\mathcal{X}, \mathcal{X}')\) be the Zariski open subset of \(D_{\mathcal{X} \times_S \mathcal{X}'/S}\) which represents the functor \(\mathcal{I} \colon (\mathrm{An}/S)^\circ \to \mathrm{Sets}\) defined by 
$$\mathcal{I}(T) =\{\text{the set of \(T\)-isomorphisms $\psi \colon \mathcal{X} \times_S T \to \mathcal{X}' \times_S T$}\},$$ where \(\mathrm{An}/S\) is the category of complex spaces over \(S\). 

Let $f:X\rightarrow S$ be a proper morphism of complex spaces. We call $f$ a \textit{K\"ahler morphism}, if there exists an open covering $\{U_{\alpha}\}$ of $X$ and a system of $C^{\infty}$ functions, $\{p_{\alpha}\}$, each defined on $U_{\alpha}$ such that for every $s\in S$, $p_{\alpha}$ is strictly plurisubharmonic when it is restricted to $U_{\alpha}\cap X_s$ and $p_{\alpha}-p_{\beta}$ is pluriharmonic on $U_{\alpha}\cap U_{\beta}$. If $p_{\alpha}-p_{\beta}$ is pluriharmonic on $U_{\alpha}\cap U_{\beta}\cap X_s$, and others are the same as above, then $f$ is called a \textit{weakly K\"ahler morphism}. Then $f$ is called a \textit{Fujiki morphism} if there exists a proper and K\"ahler morphism $g:Y\rightarrow S$, and a generically surjective meromorphic $S$-map $h:Y\rightarrow X.$ And $f$ is called a locally \textit{Fujiki morphism} if there is an open covering $\{U_{\alpha}\}$ of $S$ such that $f|_{f^{-1}(U_{\alpha})}:{f^{-1}(U_{\alpha})}\to U_{\alpha}$ is a Fujiki morphism for any $\alpha$.

For example, any proper K\"ahler morphism, Moishezon morphism and smooth morphism with Moishezon fibers are locally Fujiki morphisms. In particular, if $S$ is a point, then $X$ is defined to be a K\"ahler space. A reduced compact complex space $X$ is said to be \emph{in Fujiki class $\mathcal{C}$} if there is a compact K\"ahler manifold $Y$ and a meromorphic surjective map $h:Y\rightarrow X$. Any fiber of a locally Fujiki morphism is in Fujiki class $\mathcal{C}$. Varouchas \cite{Va84} proves that any reduced complex space in Fujiki class $\mathcal{C}$ is bimeromorphic to a compact K\"ahler manifold.

\begin{rema}
If $f$ is K\"ahler and $\{p_{\alpha}\}$ as above, then $\{\sqrt{-1}\partial\overline{\partial}p_{\alpha}\}$ give a real closed $(1,1)$-form $\omega$ globally defined on $X$ and $\omega|_{X_s}$ is a K\"ahler form on the fiber $X_s$ for any $s\in S$. If $f$ is weakly K\"ahler, we can just obtain a family of K\"ahler forms $\sqrt{-1}\partial\overline{\partial}p_{\alpha|_{X_s}}$ on the fibers which may not be restriction of a global form on $X$. This is the difference between K\"ahler morphisms and weakly K\"ahler morphisms. Even though the reduction $X_{\text{red}}$ is K\"ahler, $X$ can be non-K\"ahler (e.g. \cite[Example (3.9)]{Be83}).
\end{rema}

We give some functorial properties about Fujiki morphisms which are also true for K\"ahler morphisms.
\begin{prop}[{\cite[(2.4)]{Fu78/79}}]
Let $f:X\to S$ and $g:Y\to S$ both be Fujiki morphisms. Then
\begin{enumerate}
\item[$(1)$] ${f}{\times_{S}} {g}: X{\times_{S}}Y\to S$ is still a Fujiki morphism.
\item[$(2)$] Let $X'$ be a subspace of $X$. Then $f|_{X'}:X'\to S$ is a Fujiki morphism.
\item[$(3)$] Let $S'\to S$ be a morphism where $S'$ is a reduced complex space. Then the natural morphism $(X\times_{S}S')_{\text{red}}\to S'$ is Fujiki.
\end{enumerate}
\end{prop}
By the aforementioned homeomorphism and the fact that properness is a local property over the base, the following important lemma follows.

\begin{lemm}[{\cite[Theorem 4.5 and Proposition 4.8] {Fu78}}]\label{properness}
Let $\pi:\mathcal{X}\rightarrow S$ be a proper locally Fujiki morphism between complex spaces. Then the natural morphism from every irreducible component of relative Barlet cycle space $\mathcal{C}(\mathcal{X}/S)$ to $S$ is proper.
\end{lemm}

\begin{rema}
In particular, if $S$ is a point, then we obtain the absolute case. Fujiki \cite[Theorem 5.3]{Fu78/79} proves that if $X$ is a complex space such that $X_{\text{red}}$ is in the Fujiki class $\mathcal{C}$, then every irreducible component of the Barlet space $\mathcal{C}(X)$ is compact.
\end{rema}

\begin{prop}[{\cite[Proposition~2.6]{GLR13}}]\label{local properness}
Let \(\pi: \mathcal{X} \to B\) be a smooth family. If some fiber \(X_0\) is K\"ahler, then there is an open neighborhood \(U\) of \(0\) in \(B\) such that each connected component of the relative Barlet space \(\mathcal{C}(\pi^{-1}(U)/U)\) is proper over \(U\). Moreover, if all fibers are K\"ahler and $B$ is simply connected, each connected component of the relative Barlet space \(\mathcal{C}(\mathcal{X}/B)\) is proper over \(B\).
\end{prop}
\begin{proof}
The local version follows from \cite[Proposition~2.6]{GLR13}. Now we give a proof of global case here. 

First construct a global K\"ahler form in the fiber directions. For each \(b\in B\), by the K\"ahler stability of Kodaira–Spencer \cite[Theorem 15]{KS60}, there exist a neighborhood \(V_b\ni b\) and a smooth real \(2\)-form \(\omega_b\) on \(\pi^{-1}(V_b)\) such that
$
\omega_b|_{X_t}
$
is a K\"ahler form for every \(t\in V_b\). Take a locally finite open cover \(\{V_i\}\) and a subordinate smooth partition of unity \(\{\rho_i\}\), where \(\operatorname{Supp}\rho_i\Subset V_i\). Let
\[
\Omega:=\sum_i (\pi^*\rho_i)\omega_i .
\]
This sum is locally finite, so \(\Omega\) is smooth. Moreover, for any \(t\in B\),
\[
\Omega_t:=\Omega|_{X_t}
 =\sum_i\rho_i(t)\,\omega_i|_{X_t}
\]
is a K\"ahler form.

Fix a connected component \(\Gamma\subset\mathcal{C}_q(\mathcal X/B)\), denote the restriction map by
\[
r:\Gamma\longrightarrow B,
\]
and let \(Z_{\gamma}\subset X_{r(\gamma)}\) be the \(q\)-cycle corresponding to \(\gamma\).

Since \(\pi\) is a proper submersion, Ehresmann's theorem gives that \(\pi\) is a \(C^\infty\)-locally trivial fibration. Therefore
\[
\mathscr H_{2q}:=\{H_{2q}(X_b,\mathbb R)\}_{b\in B}
\]
forms a local system. The universal cycle family gives a locally constant section
\[
\gamma\longmapsto [Z_{\gamma}]\in (r^*\mathscr H_{2q})_{\gamma}.
\]
Since \(B\) is simply connected, \(\mathscr H_{2q}\) is a constant local system. And since \(B\) is connected, there exists a fixed class
\[
\alpha\in H_{2q}(X_{s_0},\mathbb R)
\]
such that, under this trivialization,
\[
[Z_{\gamma}]=\alpha,\qquad \gamma\in \Gamma.
\]

Define
\[
\lambda(\gamma):=\int_{Z_{\gamma}}\Omega_{r(\gamma)}^q .
\]
Let \(\alpha_b\) be the flat extension of \(\alpha\), and set
\[
\varphi(b):=\big\langle [\Omega_b^q],\alpha_b\big\rangle .
\]
Since \(\Omega\) is smooth, \(\varphi:B\to\mathbb R\) is continuous and
\begin{equation}\label{cap product}
    \lambda(\gamma)
 =\big\langle[\Omega_{r(\gamma)}^q],[Z_{\gamma}]\big\rangle
 =\varphi(r(\gamma)).
\end{equation}

Now take any compact set \(K\Subset B\). By (\ref{cap product}), there exists \(M_K>0\) such that
\[
\int_{Z_{\gamma}}\Omega_{r(\gamma)}^q\le M_K
\qquad
\text{for all }\gamma\in r^{-1}(K).
\]
On the other hand, \(\pi^{-1}(K)\) is compact. Take an arbitrary Hermitian metric \(\eta\) on \(\mathcal X\). Since \(\Omega\) is positive definite in the fiber directions, compactness gives a constant \(C_K>0\) such that on the vertical tangent space of \(\pi^{-1}(K)\),
\[
\eta\le C_K\Omega.
\]
Hence for \(\gamma\in r^{-1}(K)\),
\[
\int_{Z_{\gamma}}\eta^q
 \le C_K^q\int_{Z_{\gamma}}\Omega_{r(\gamma)}^q
 \le C_K^q M_K.
\]
The supports of all these cycles are also contained in the fixed compact set \(f^{-1}(K)\).

By Bishop's theorem, 
$
r^{-1}(K)
$
is compact. Hence \(\pi:\Gamma\to B\) is proper.
\end{proof}

\begin{rema}
Without the simple connectedness of the base, Fujiki \cite[Remark 4.3]{Fu78} shows that properness may fail for \(\mathcal{C}(\mathcal{X}/B) \to B\) even if \(\mathcal{X}\) is compact and all fibers of \(\pi: \mathcal{X} \to B\) are projective.
\end{rema}

\begin{lemm}[{\cite[Proposition 4.8]{Fu78/79}}]\label{surjective properness}
Let $f:X\to S$ be a proper morphism of complex spaces and $g: Y\to X$ a proper surjective $S$-morphism. If the canonical morphism from every irreducible component of $\mathcal{C}(Y/S)$ to $S$ is proper, then so is $\mathcal{C}(X/S)$.
\end{lemm}

\subsection{Uniruled and ruled complex space}
In this subsection, we recall the definitions of uniruled and ruled complex spaces. And we recall some characterization of ruled complex spaces and uniruled manifolds.
\begin{defi}
 Let \( X \) be an irreducible compact complex space. Then: 
\begin{enumerate}
    \item \( X \) is called \textit{ruled} if there exist a compact complex manifold \( N \) and a holomorphic vector bundle \( E \) of rank $>1$ over \( N \) such that \( X \) is bimeromorphic to \( \mathbb{P}(E) \).
    \item \( X \) is called \textit{uniruled} if there exist \( N \) and \( E \) as above such that there exists a generically surjective meromorphic map \( \lambda : \mathbb{P}(E) \to X \) which is not factored by \( \mu \) and a meromorphic map \( N \to X \) where $\mu: \mathbb{P}(E)\to N$.
\end{enumerate}
\end{defi}
\begin{rema} If \( X \) is Moishezon and uniruled, then we can take the above \( \lambda \) to be generically finite.
\end{rema}

\begin{exam}
Uniruledness and ruledness are equivalent in dimension two. But a smooth cubic threefold $X\subset \mathbb{P}^4$ is uniruled but non-ruled.
\end{exam}

\begin{defi}
Let \( g : Z \to T \) and \( \psi : Z \to X \) be morphisms of compact irreducible complex spaces. Then we call the pair \( (g : Z \to T, \psi : Z \to X) \) a \textit{covering family of rational curves} on \( X \) if the following conditions are satisfied:
\begin{enumerate}
    \item \( \psi \) is surjective and
    \item there exists a Zariski open subset \( U \subseteq T \) such that for all \( t \in U \), \( Z_t \) are isomorphic to \( \mathbb{P}^1 \) and \( \dim \psi(Z_t) = 1 \).
\end{enumerate}
\end{defi}

\begin{lemm}[{\cite[Lemma 2.2]{Fu81}}]\label{bimeromorphic invariant uniruledness}
Let $X$ be an irreducible and reduced compact complex space in Fujiki class $\mathcal{C}$. Then $X$ is uniruled if and only if $X$ admits a covering family of rational curves.
\end{lemm}

Fujiki gives a sufficient condition to characterization of ruledness of Fujiki complex space.
\begin{prop}[{\cite[Proposition 5.10]{Fu78}}]\label{Fujiki ruled}
Let $X$ be a compact complex space in Fujiki class $\mathcal{C}$. If the linear part of $\text{Aut}_0(X)$ is nontrivial, then $X$ is ruled.
\end{prop}

Recently, W. Ou \cite[Theorem 1.1]{Ou25} proves the Boucksom--Demailly--Paun--Peternell conjecture which characterizes uniruled compact K\"ahler manifolds.

\begin{theo}[{\cite[Theorem 1.1]{Ou25}}]
Let $X$ be a compact K\"ahler manifold. Then $X$ is uniruled if and only if the canonical line bundle $K_X$ is not pseudo-effective.
\end{theo}

\begin{rema}
Boucksom--Demailly--P$\breve{\textrm{a}}$un--Peternell \cite[0.3. Corollary]{BDPP13} proves the above theorem in projective case. Hacon--Li--Rao \cite[Lemma 2.38]{HLR26} proves it in the case of compact K\"ahler variety with canonical singularity and gives two examples due to Koll\'ar  and Totaro in \cite[Remark 2.39]{HLR26} which says that the theorem is not true in the the case of log terminal singularity.
\end{rema}

Similarly, we can easily generalized the above theorem to the compact manifold in the Fujiki class $\mathcal{C}$.
\begin{lemm}\label{uniruledness}
Let $X$ be a compact complex manifold in Fujiki class $\mathcal{C}$, then $X$ is uniruled if and only if the canonical line bundle $K_X$ is not pseudoeffective.
\end{lemm}
\begin{proof}
Let $\pi:Y\rightarrow X$ be a resolution such that $Y$ is a compact K\"ahler manifold and $K_{Y}=\pi^*{K_X}+E$ where $E$ is an effective $\pi$-exceptional divisor. If $X$ is uniruled, then $Y$ is uniruled by Lemma \ref{bimeromorphic invariant uniruledness} and thus $K_Y$ is not pseudoeffective by \cite[Theorem 1.1]{Ou25}. Of course, $K_X=\pi_{*}K_Y$ is also not pseudoeffective. 

Conversely, assume that $K_X$ is not pseudoeffective. If $K_Y$ is pseudoeffective, then there is a positive closed current $T\in c_1(K_Y)$. Then $\pi_*T\in c_1(K_X)$ is a positive closed current, which is a contradiction. Thus, $K_Y$ is not pseudoeffective and thus $Y$ is uniruled by \cite[Theorem 1.1]{Ou25} again. So is $X$.
\end{proof}
Fujiki proved that the locus of uniruled manifolds in a smooth locally Fujiki morphism is empty or the whole base, and the intersection of the locus of ruled manifolds with a relative compact open subset is a union of at most countably many analytic subsets in a smooth Moishezon morphism. Let \(f \colon X \to S\) be a  smooth family. 
\begin{prop}[{\cite[Proposition 2.3]{Fu81}}]
Suppose that $f$ is locally Fujiki and that \(S\) is connected. If some fiber of $f$ is uniruled, then all fibers of $f$ are uniruled.
\end{prop}

\begin{prop}[{\cite[Proposition 3.3]{Fu81}}]\label{ruled locus in Moishezon family}
Set \(R=\{s \in S: X_s \text{ is ruled}\}\). Suppose that \(f\) is Moishezon. Then for any relatively compact open subset \(S'\) of \(S\), \(R \cap S'\) is a union of at most countably many analytic subsets of \(S'\).
\end{prop}

\section{Rigidity in biholomorphic type}\label{section3}
In this section, we prove several biholomorphic rigidity results on non-ruled manifolds in K\"ahler and Fujiki cases.
\subsection{K\"ahler case}
In this subsection, we prove the biholomorphic locus to a fixed non-ruled K\"ahler manifold is at most countable union of analytic subsets.

Fujiki gives the following useful isomorphism criterion for bimeromorphic maps.
\begin{theo}[{\cite[Theorem 4.3]{Fu81a}}]\label{iso non-ruled}
Let $f:X_1 \dashrightarrow X_2$ be a bimeromorphic map over $\Delta$ and $f$ an isomorphism over $\Delta^*=\Delta\setminus\{0\}$. Assume that $g_i: X_i\to \Delta$ are smooth families for $i=1,2$.
Suppose that there exist a K\"ahler class \( \alpha \in H^2(X_1, \mathbb{R}) \) and a semipositive class \( \beta \in H^2(X_2, \mathbb{R}) \) such that \( f_*(\alpha)_s = \beta_s \) for some \( s \in \Delta^* \).  Then \( f \) is isomorphic if either of \( X_{i0} \) is non-ruled for $i=1,2$.
\end{theo}

\begin{prop}\label{iso criterion}
Let $\phi:\mathcal{X}\dashrightarrow  F\times\Delta$ be a bimeromorphic map over $\Delta$,  $g_1:\mathcal{X}\to \Delta$ and $g_2:F\times\Delta \to\Delta$ smooth families of compact K\"ahler manifolds. Assume that $\phi|_{g_{1}^{-1}(\Delta^*)}$ is an isomorphism and $F$ is non-ruled. Then $\phi$ is an isomorphism.
\end{prop}
\begin{proof}
Take a K\"ahler form \(\omega_0\) on the central fiber \(X_0\). By Ehresmann's theorem and the contractibility of \(\Delta\), the restriction map
\[
H^2(\mathcal X,\mathbb R)\longrightarrow H^2(X_0,\mathbb R)
\]
is an isomorphism. Let \(\alpha\in H^2(\mathcal X,\mathbb R)\) be the unique lift of \([\omega_0]\), and write \(\alpha_t=\alpha|_{X_t}\).

The classes $\alpha_t$ form a flat section of the local system
$R^2(g_1)_*\mathbb R$. Since $\Delta$ is simply connected,
the Gauss--Manin connection induces a natural identification
\[
H^2(X_t,\mathbb C)\simeq H^2(X_0,\mathbb C)
\]
for every $t\in\Delta$.

The following usage of Hodge theory is inspired by Li's work \cite{Li26}. By the holomorphy of the period map
\cite[Theorem 10.9 and Section 10.2.1]{Vo02},
the Hodge filtration defines a holomorphic map
\[
\mathcal P^{1,2}:\Delta\longrightarrow
\operatorname{Gr}\bigl(r,H^2(X_0,\mathbb C)\bigr),
\qquad
t\longmapsto F^1H^2(X_t,\mathbb C),
\]
where $r=\dim_{\mathbb C}F^1H^2(X_0,\mathbb C)$.

Since $\phi$ induces a biholomorphic isomorphism
\[
g_1^{-1}(\Delta^*)\simeq F\times\Delta^*
\]
over $\Delta^*$, the induced isomorphism of local systems
preserves the Hodge filtration. Consequently,
$\mathcal P^{1,2}$ is constant on $\Delta^*$ and thus on the whole disc $\Delta$ 
by continuity.

As $\alpha_0=[\omega_0]\in H^{1,1}(X_0,\mathbb R)$ and
the section $(\alpha_t)_{t\in\Delta}$ is flat, we obtain
\[
\alpha_t\in F^1H^2(X_t,\mathbb C)\cap H^2(X_t,\mathbb R)
=H^{1,1}(X_t,\mathbb R)
\]
for every $t\in\Delta$.

Take a smooth real closed two-form \(\theta\) representing \(\alpha\). Since each fiber is compact and K\"ahler, the upper semicontinuity of the Hodge numbers together with the local constancy of the second Betti number \(b_2=\sum_{r+s=2}h^{r,s}\) implies that \(h^{0,2}(X_t)\) is locally constant. By Grauert's theorem, \(R^2{(g_1)}_*\mathcal O_{\mathcal X}\) is locally free, and its fiber at \(t\) is naturally isomorphic to \(H^2(X_t,\mathcal O_{X_t})\). The unit disk is a Stein space, so the Leray spectral sequence and Cartan's Theorem B give
\[
H^2(\mathcal X,\mathcal O_{\mathcal X})
\simeq H^0\!\left(\Delta,R^2{(g_1)}_*\mathcal O_{\mathcal X}\right).
\]
Under this isomorphism,  \([\theta^{0,2}]_{\overline{\partial}}|_{X_t}=[\theta^{0,2}|_{X_t}]_{\overline{\partial}_{t}}\) is the \((0,2)\)-component of \(\alpha_t\), vanishes identically and thus $[\theta^{0,2}]_{\overline{\partial}}=0$. So there exists a smooth \((0,1)\)-form \(u\) on $\mathcal{X}$ such that \(\theta^{0,2}=\bar\partial u\). Therefore
\[
\eta=\theta-d(u+\bar u)
\]
is a closed real \((1,1)\)-form on \(\mathcal X\) representing \(\alpha\).

On \(X_0\), \(\eta|_{X_0}\) is cohomologous to \(\omega_0\). By the \(\partial\bar\partial\)-lemma, there exists a smooth real function \(h\) such that
\[
\omega_0-\eta|_{X_0}=i\partial\bar\partial h.
\]
Extend \(h\) smoothly as a real function \(\widetilde h\) on \(\mathcal X\), and replace \(\eta\) by \(\eta+i\partial\bar\partial\widetilde h\). Now \(\eta|_{X_0}=\omega_0\). Notice that \(\eta\) is positive definite in the fiber tangent directions on \(X_0\) and \(X_0\) is compact. So one can take a uniform \(M>0\) such that
\[
\Omega=\eta+M g_1^*(i\,dt\wedge d\bar t)
\]
is positive definite on the entire tangent space \(T_x\mathcal X\) for every \(x\in X_0\). By the openness of positive definiteness and the properness of \(g_1\), there exists \(\varepsilon>0\) such that \(\Omega\) is a K\"ahler form on \(g_1^{-1}(\Delta_\varepsilon)\), where \(\Delta_\varepsilon:=\{t\in\Delta:|t|<\varepsilon\}\).

Choose any \(t_0\in\Delta_\varepsilon\setminus\{0\}\). Via the biholomorphic map \(\phi_{t_0}:X_{t_0}\to F\), define
\[
\omega_F=(\phi_{t_0}^{-1})^*(\Omega|_{X_{t_0}}),
\qquad
B=\operatorname{pr}_F^*\omega_F.
\]
Then \(\omega_F\) is a K\"ahler form on \(F\), \(B\) is a closed semi-positive \((1,1)\)-form on \(F\times\Delta_\varepsilon\), and
\[
(\phi_{t_0})_*[\Omega|_{X_{t_0}}]
=[B|_{F\times\{t_0\}}].
\]
Since the target projection \(F\times\Delta_\varepsilon\to\Delta_\varepsilon\) is smooth and its central fiber \(F\) is not ruled, Theorem \ref{iso non-ruled} implies that \(\phi\) is a biholomorphic isomorphism on \(\Delta_\varepsilon\). Furthermore, since \(\phi\) is an isomorphism on \(\Delta^*\), we obtain that \(\phi:\mathcal X\to F\times\Delta\) is a biholomorphic isomorphism on the entire unit disk.
\end{proof}

Without the condition of restriction on the non-ruledness, there are counterexamples.
\begin{rema}[{\cite[5 Example]{Wa73}}]
\label{jump}
 Kodaira constructs a smooth family of surfaces  $\pi:\mathcal{X}\to \Delta$ with $X_t\cong \mathbb{P}^1\times \mathbb{P}^1$ for $t\ne 0$ and $X_0\ncong \mathbb{P}^1\times \mathbb{P}^1$. Moreover, $$H^{i}(X_0,\Theta_0)>H^{i}(X_t,\Theta_t)$$ for $i=0,1$, but $$H^{2}(X_0,\Theta_0)=H^{2}(X_t,\Theta_t)=0$$ for $t\ne 0$.
\end{rema}

\begin{theo}\label{analytic locus}
Let $f:\mathcal{X}\to S$ be a smooth family of compact K\"ahler manifolds over a connected complex manifold. Assume that $F$ is a non-ruled K\"ahler manifold. Then the biholomorphic locus
\[
L_F=\{s\in S:X_s\simeq F\}
\]
is locally a union of at most countably many closed analytic subsets. Moreover, if \(S\) is simply connected, then \(L_F\) is a union of at most countably many closed analytic subsets on all of \(S\).
\end{theo}
\begin{proof}
Let $n=\dim F$. For any $s_0\in S$, Proposition \ref{local properness} shows that there is an open neighborhood $U$ such that each connected component of the relative Barlet space 
$\mathcal{C}_n(\pi^{-1}(U)\times_U (F\times U)/U)$ is proper to $U$. And $\mathcal{C}_n(\pi^{-1}(U)\times_U (F\times U)/U)$ has only countable connected components denoted by $C_i$ for $i\in \mathbb{N}$.

 Let $\mathscr U_i\to C_i$ be the universal cycle. Denote by
\[
\rho_X:\mathscr U_i\to \mathcal X_U\times_U C_i,
\qquad
\rho_F:\mathscr U_i\to (F\times U)\times_U C_i
\]
the two relative projections, respectively.

By upper semicontinuity of fiber dimensions, the loci where
the fibers of $\rho_X$ or $\rho_F$ have positive dimension are
closed analytic subsets. Since the projections of the universal
cycle are proper, their images in $C_i$ are closed analytic by
Remmert's theorem. Hence there is a Zariski open subset
$C_i^\circ\subset C_i$ on which both projections $p_{X_s,z}$ and $p_{F,z}$
\[
|Z_z|\longrightarrow X_s,
\qquad
|Z_z|\longrightarrow F
\]
are finite, where $z\in {C}_{i}^{\circ}$ and $|Z_z|$ denotes its support. 

For $z\in C_i^\circ$, define the cycle-theoretic degrees by
\[
(p_{X_s,z})_*Z_z=d_X(z)[X_s],
\qquad
(p_{F,z})_*Z_z=d_F(z)[F].
\]
The functions $d_X$ and $d_F$ are locally constant on
$C_i^\circ$ by \cite[p. 26]{Ba99}. 
Consequently by \cite[Proposition 14.7]{GPR94},
\[
G_i=\{z\in C_i^\circ:d_X(z)=d_F(z)=1\}
\]
is open and closed in $C_i^\circ$, and thus open in $C_i$.

Suppose that there is a boundary point \(z\in\overline{G_i}\setminus G_i\). Take an analytic disk \(h:\Delta\to C_i\) by \cite[Lemma 5.1]{Ma16}  such that \(h(0)=z\) and \(h(\Delta^*)\subset G_i\). Pull back the universal cycle along this disk and then the closure of the isomorphism graphs over the punctured disk gives a bimeromorphic map from the pulled-back family to \(F\times\Delta\), which is an isomorphism over \(\Delta^*\). By Proposition \ref{iso criterion}, this map is an isomorphism on all of \(\Delta\). Its graph family agrees with \(h\) on \(\Delta^*\), so by the uniqueness of cycle limits in the Barlet space, \(h(0)=z\) is also an isomorphism graph, which is a contradiction.

Therefore \(G_i\) is an open and closed analytic subset of \(C_i\), and thus  \(G_i\to U\) is proper. By Remmert's theorem, its image 
\[
L_{F,G_i}
=\bigl\{s\in U:\ \text{there exists a biholomorphic map }u:X_s\to F
       \text{ satisfying }[\Gamma_u]\in G_i\}
\]
is a closed analytic subset of \(U\), and \(L_F\cap U=\bigcup_{i\in \mathbb{N}} L_{F,G_i}\). 

If \(S\) is simply connected, we use Proposition \ref{local properness} again and the same argument gives the global conclusion.
\end{proof}

Indeed, there is an example shows the biholomorphic locus of a fixed non-ruled compact K\"ahler manifold is a proper infinitely countable dense subset.
\begin{exam}
Let \(\Lambda=\mathbb Z+i\mathbb Z\), \(\tau=i\sqrt2\). For \(z\in\Delta\), define
\[
\Gamma_z=\big\langle(1,0),(i,0),(0,1),(z,\tau)\big\rangle_{\mathbb Z},
\qquad
X_z=\mathbb C^2/\Gamma_z.
\]
These four periods form a real basis of \(\mathbb C^2\) for every \(z\), and they vary holomorphically with \(z\). Hence the corresponding lattice translations give a proper smooth holomorphic family \(\mathcal X\to\Delta\). Each fiber is a compact K\"ahler complex torus. Take
\[
F=X_0=(\mathbb C/\Lambda)\times\bigl(\mathbb C/(\mathbb Z+\tau\mathbb Z)\bigr).
\]
It contains no rational curves, so it satisfies the non-ruled assumption of the theorem. Set \(L_F=\{z\in\Delta:X_z\simeq F\}\).

First we prove that \(L\) is dense. If \(z=p+q\tau\), where \(p,q\in\Lambda\), then the complex linear transformation
\[
(u,v)\longmapsto(u-qv,v)
\]
maps \(\Gamma_z\) to \(\Gamma_0\). In fact, the images of the last two generators are \((-q,1)\) and \((p,\tau)\), respectively, and \(p,q\in\Lambda\). Therefore
\[
(\Lambda+\tau\Lambda)\cap\Delta\subseteq L_F.
\]
Also, since
\[
\Lambda+\tau\Lambda
=(\mathbb Z+\sqrt2\,\mathbb Z)+i(\mathbb Z+\sqrt2\,\mathbb Z) 
\]
is dense in \(\mathbb C\), \(L_F\) is dense in \(\Delta\).

Next we prove that \(L\) is at most countable. If \(X_z\simeq F\), then after translating so that the isomorphism preserves the origin, it lifts to an invertible complex linear map \(A:\mathbb C^2\to\mathbb C^2\) satisfying \(A\Gamma_z=\Gamma_0\). Write
\[
a=A(1,0),\qquad b=A(0,1),\qquad c=A(z,\tau).
\]
Then \(a,b,c\in\Gamma_0\), and
\[
c=za+\tau b,\qquad a\ne0.
\]
Each triple \((a,b,c)\) corresponds to at most one \(z\). Since \(\Gamma_0^3\) is countable, \(L\) is at most countable. 
Therefore, \(L\) is a countable dense proper subset of the unit disk.
\end{exam}

The local rigidity of non-ruled K\"ahler manifolds implies its global rigidity.
\begin{coro}\label{local-global-rigid}
Let $\pi:\mathcal{X}\to \Delta$ be a smooth family of compact K\"ahler manifolds and fix a non-ruled K\"ahler manifold $F$. If there is an open subset $U\subset \Delta$ such that $X_t\cong F$ for $t\in U,$ then $X_t\cong F$ for any $t\in S$.
\end{coro}

\subsection{Fujiki case}
In this subsection, we prove in a smooth family of non-ruled manifolds in the Fujiki class $\mathcal{C}$, if it is trivial at one point, then it is trivial everywhere.

Below we give a proof using Kuranishi deformation theory and compact group equivalence. This method does not require proving the compactness of the relative Barlet space.
\begin{theo}\label{torus invariance}
Let \(f:\mathcal X\to S\) be a smooth family. Assume that the identity component of the automorphism group of the central fiber $\text{Aut}_0(X_0)$ is a complex torus, then after shrinking \(S\),
\[
\dim H^0(X_s,\Theta_{X_s})
=
\dim H^0(X_0,\Theta_{X_0})
\]
for any $s\in S$.
\end{theo}

\begin{proof}
Let
\[
G=\operatorname{Aut}_0(X_0),\qquad
r=\dim_{\mathbb C}G.
\]
Since
\[
\operatorname{Lie}(G)
\simeq H^0(X_0,\Theta_{X_0}),
\]
it suffices to prove that for \(s\) sufficiently close to \(0\),
\[
h^0(X_s,\Theta_{X_s})\geq r.
\]

\emph{Step 1: Prove that the action of \(G\) on cohomology $H^{1}(X_0,\Theta_{X_0})$ is trivial.}

The natural action of the automorphism group induces a holomorphic representation
\[
\rho:G\longrightarrow
\operatorname{GL}\bigl(H^1(X_0,\Theta_{X_0})\bigr).
\]
Since \(G\) is a complex torus, in particular it is a connected compact complex manifold. 
Choose a basis of $H^{1}(X_0,\Theta_{X_0})$, and then each matrix coefficient of \(\rho\) is a holomorphic function on \(G\). 
By the maximum modulus principle on a connected compact complex manifold, these holomorphic functions are all constant. And as
$
\rho(e)=\operatorname{Id},$ 
we have
\[
{\rho(g)=\operatorname{Id},\quad \text{for any $g\in G$}.}
\]

 \emph{Step 2: Construct a \(G\)-equivariant Kuranishi family.}

View \(G\) as a compact real Lie group and its real dimension is \(2r\). 
Take an arbitrary Hermitian metric \(h\) on \(X_0\), and average it by the normalized Haar measure on \(G\):
\[
\widetilde h=\int_G g^*h\,d\mu(g).
\]
This yields a \(G\)-invariant Hermitian metric.

Consider the Dolbeault complex
\[
A^{0,\bullet}(X_0,\Theta_{X_0}).
\]
Since the metric $\widetilde{h}$ is \(G\)-invariant, the action of \(G\) commutes with the following operators by \cite[Lemma 4.1]{Do22}:
\[
\bar\partial,\quad
\bar\partial^*,\quad
\Delta_{\bar\partial},\quad
\mathcal H,\quad
\mathcal G,
\]
where \(\mathcal H\) is the harmonic projection and \(\mathcal G\) is the Green operator.

By Dolbeault–Hodge theory,
\[
\mathcal H^{0,1}(X_0,\Theta_{X_0})
\simeq H^1(X_0,\Theta_{X_0}).
\]
Combining with Step 1, every harmonic element is \(G\)-invariant. 
Let
\[
\eta_1,\ldots,\eta_m
\]
be a basis of the harmonic space $\mathcal H^{0,1}(X_0,\Theta_{X_0})$, and write
\[
\eta(t)=\sum_{i=1}^{m}t_i\eta_i.
\]
In the Kuranishi construction (see \cite{Ku62}), a sufficiently small parameter \(t\) corresponds to the unique small solution of the following equation:
\begin{equation}\label{MC equation}
\varphi(t)=
\eta(t)+\frac12\bar\partial^*\mathcal G
[\varphi(t),\varphi(t)].
\end{equation}
Here we adopt the sign convention for the Maurer–Cartan equation as
\[
\bar\partial\varphi
=\frac12[\varphi,\varphi].
\]

For any \(g\in G\), since the above operators and the Kodaira–Spencer bracket are all compatible with the group action, and
\[
g^*\eta(t)=\eta(t),
\]
applying \(g^*\) to (\ref{MC equation}) yields
\[
g^*\varphi(t)=
\eta(t)+\frac12\bar\partial^*\mathcal G
[g^*\varphi(t),g^*\varphi(t)].
\]
By the uniqueness of small solutions to the Kuranishi equation,
\begin{equation}\label{pull back}
{g^*\varphi(t)=\varphi(t).}
\end{equation}

Let
\[
\pi:\mathcal K\longrightarrow K
\]
be the Kuranishi family obtained from the above construction, where the Kuranishi space is given by the obstruction equation
\[
K=\left\{
t:\mathcal H[\varphi(t),\varphi(t)]=0
\right\}.
\] 
For \(t\in K\), let \(J_t\) be the integrable complex structure determined by \(t\). 
From (\ref{pull back}) we see that
\[
g^*J_t=J_t,\qquad \forall g\in G.
\]
Therefore, the original action of \(G\) on the underlying smooth manifold still consists of biholomorphic automorphisms for each deformed complex structure \(J_t\).

\emph{Step 3: Estimate the dimension of holomorphic vector fields on deformed fibers.}

Let \(M\) be the underlying smooth manifold of \(X_0\), and let
\[
\mathfrak g_{\mathbb R}
=\operatorname{Lie}_{\mathbb R}(G).
\]
Then
\[
\dim_{\mathbb R}\mathfrak g_{\mathbb R}=2r.
\]
For any \(\xi\in\mathfrak g_{\mathbb R}\), let \(V_\xi=\left. \frac{d}{ds} \right|_{s=0} \exp(s\xi)\) be the corresponding real fundamental vector field.

By Step 2, the action of \(G\) preserves each \(J_t\), so
\[
\mathcal{L}_{V_\xi} J_t = \left. \frac{d}{ds} \right|_{s=0} \exp(s\xi)^* J_t = \left. \frac{d}{ds} \right|_{s=0} J_t = 0.
\]
Therefore its \((1,0)\)-part
\[
V_{\xi,t}^{1,0}
=\frac12(V_\xi-\sqrt{-1}J_tV_\xi)
\]
is a holomorphic vector field on \(\mathcal K_t\). 
Thus we obtain a real linear map
\[
\begin{aligned}
\Psi_t:\mathfrak g_{\mathbb R}
&\longrightarrow H^0(\mathcal K_t,\Theta_{\mathcal K_t}),\\
\xi&\longmapsto V_{\xi,t}^{1,0}.
\end{aligned}
\]

Next we prove that \(\Psi_t\) is injective. 
If
\[
\Psi_t(\xi)=0,
\]
then since \(V_\xi\) is a real vector field,
\[
V_\xi=
V_{\xi,t}^{1,0}
+\overline{V_{\xi,t}^{1,0}}=0.
\] 
More precisely, for any \(x\in X_0\), we have
\[
\left.\frac{d}{ds}\right|_{s=0}
\exp(s\xi)(x)=0.
\]
Since \(V_\xi\) vanishes at every point, the flow of \(\exp(s\xi)\) is constant on \(X_0\), so
\[
\exp(s\xi)(x)=x
\qquad\text{for all }x\in X_0,\ s\in\mathbb R.
\]
Hence \(\exp(s\xi)\) is the identity automorphism on \(X_0\). 
Since \(G=\operatorname{Aut}_0(X_0)\) is itself the automorphism group acting on \(X_0\), this action is effective, i.e.,
\[
\ker\bigl(G\curvearrowright X_0\bigr)=\{\text{id}\}.
\]
Therefore
\[
\exp(s\xi)=\text{id}\qquad\text{for all }s,
\]
and thus 
\[
\xi=0.
\] 
This proves the injectivity of \(\Psi_t\).

Comparing real dimensions, we obtain
\[
\begin{aligned}
2h^0(\mathcal K_t,\Theta_{\mathcal K_t})
&=\dim_{\mathbb R}
H^0(\mathcal K_t,\Theta_{\mathcal K_t})\\
&\geq \dim_{\mathbb R}\mathfrak g_{\mathbb R}\\
&=2r.
\end{aligned}
\]
Hence
\[
{
h^0(\mathcal K_t,\Theta_{\mathcal K_t})\geq r.
}
\]

 \emph{Step 4: Use the completeness of the Kuranishi family.}

By the local completeness of the Kuranishi family \cite[Chapter 6, \S\ 6.3, Theorem~6.5]{Ko86}, after shrinking \(S\), the original deformation family \(\mathcal X\) is obtained by pulling back via some holomorphic map
\[
\tau:(S,0)\longrightarrow(K,0),
\]
that is, there is a Cartesian diagram:
\[
\begin{array}{ccc}
\mathcal X&\longrightarrow&\mathcal K\\
\downarrow f&&\downarrow\pi\\
S&\xrightarrow{\tau}&K.
\end{array}
\]
In particular,
\[
X_s\simeq\mathcal K_{\tau(s)}.
\]
By Step 3,
\[
h^0(X_s,\Theta_{X_s})
\geq r=h^0(X_0,\Theta_{X_0}).
\]
On the other hand, by upper semicontinuity,
\[
h^0(X_s,\Theta_{X_s})
\leq h^0(X_0,\Theta_{X_0}).
\]
Combining the two inequalities, we obtain
\[
{
\dim H^0(X_s,\Theta_{X_s})
=\dim H^0(X_0,\Theta_{X_0})
}
\]
on some neighborhood of \(0\).
\end{proof}

\begin{rema}
In the above proof, we essentially use the compactness of $\text{Aut}_0(X_0)$. But a connected complex Lie group is compact if and only if it is a complex torus (see \cite[Corollary~3.6.4]{DK00}).
\end{rema}
Then we state Schuster's local triviality theorem: 
\begin{theo}[{\cite[Theorem 4.8]{Sc69/70}}]\label{loc rigid and globally rigid}
Let \( p : X \to S \) be a proper flat holomorphic map. Assume that \( S \) is reduced, locally irreducible, and connected. Suppose there exists a point \( s_0 \in S \) where \( p \) is trivial. Then \( p \) is locally trivial everywhere if the maps
\[
S \ni s \mapsto \dim H^0(X_s, \mathcal{O}_{X_s}), \quad 
S \ni s \mapsto \dim  H^0(X_s, {\Theta}_{X_s})
\]
are constant. Here ${\Theta}_{X_s}$ is the holomorphic tangent sheaf of $X_s$.
\end{theo}

Finally, we can prove the local triviality of non-ruled manifold in the Fujiki class $\mathcal{C}$. 
\begin{theo}\label{Fujiki locus}
Let $\pi:\mathcal{X}\to \Delta$ be a smooth family. If $\pi$ is locally trivial at a point $s_0\in \Delta$, then $\pi$ is locally trivial on a Zariski dense open neighborhood $U$ of any $s\in \Delta$ provided that $X_{s}$ is a non-ruled manifold in the Fujiki class $\mathcal{C}$.
\end{theo}
\begin{proof}
Since all fibers are connected and compact,  $h^0(X_t,\mathcal{O}_{X_t})=1$ for any $t\in \Delta$. By Grauert's upper semicontinuity theorem, there is a proper analytic subset $\Delta\subset Z$ such that $h^{0}(X_t,\Theta_t)$ is constant for any $t\in U:=\Delta\setminus Z$. 

Put $G=\text{Aut}_0(X_{s})$. By Fujiki's structure theorem
\cite[Theorem~5.5]{Fu78}, there is an exact sequence
\[
1\longrightarrow L(G)\longrightarrow G
\longrightarrow T(G)\longrightarrow 1,
\]
where $L(G)$ is the linear part of $G$ and $T(G)$ is a complex torus.
Since $X_{s}$ is a non-ruled manifold in the Fujiki class $\mathcal{C}$, Proposition \ref{Fujiki ruled}
(\cite[Proposition~5.10]{Fu78}) yields $L(G)=\{1\}$.
Consequently,
\[
\text{Aut}_0(X_{s})=G\simeq T(G),
\]
is a complex torus.

By Theorem \ref{torus invariance}, $h^0(X_t,\Theta_t)$ is constant for any $t$ sufficiently close to $s$. Thus, $s\in U$. 
In conclusion, $h^0(X_t,\mathcal{O}_{X_t})$ and $h^0(X_t,\Theta_t)$ are independent of $t\in U$. Hence, Theorem \ref{loc rigid and globally rigid} implies that $\pi$ is locally trivial on $U$.   
\end{proof}

\begin{coro}
Let $\pi:\mathcal{X}\to S$ be a proper smooth family with non-ruled Fujiki fibers over connected complex manifold. If $\pi$ is locally trivial at one point, then it is locally trivial everywhere.
\end{coro}

\section{Rigidity in bimeromorphic type}\label{section4}
In this section, we prove the bimeromorphic rigidity result on non-uniruled manifolds in the Fujiki class $\mathcal{C}$ by the fiberwise bimeromorphism criterion developed by Chen--Rao--Tsai in \cite{CRT25} (based on Barlet cycle space theory).
\begin{prop}[{\cite[Corollary 4.4]{CRT25}}] \label{fiberwise bimeromorphic}
Let $\pi_1:\mathcal{X}\to S$ and $\pi_2:\mathcal{Y}\to S$ be two families. Moreover, there is a bimeromorphic map $f:\mathcal{X}\dashrightarrow \mathcal{Y}$ over $S$. Assume that the total space \( \mathcal{X} \) is smooth and let \( D \) be an irreducible component of \( (Y_s)_{\text{red}} \) for some \( s \in S \) such that \( D \) is not uniruled. Then, there exists an irreducible component \( C \) of \( (X_s)_{\text{red}} \) such that \( C \) is bimeromorphic to \( D \), induced by \( f \). In particular, if one assumes further that each fiber of \( \pi_1 \) and \( \pi_2 \) is irreducible and \( Y_t \) is not uniruled for each \( t \in S \), then $X_t:=\pi_{1}^{-1}(t)$ is bimeromorphic to $Y_t:=\pi_{2}^{-1}(t)$ induced by $f$ for any $t\in S$.
\end{prop}
Here is the main result of this section: 
\begin{theo}\label{specialization bimeromorphic}
Let $\pi:\mathcal{X}\rightarrow \Delta$ be a smooth Fujiki family and fix a non-uniruled compact complex manifold $F$. Then the bimeromorphic locus $\{t\in \Delta:X_t\ \text{is bimeromorphic to}\ F\}$ is $\Delta$ or at most  countable.
\end{theo}
\begin{proof}
Assume that there are uncountably many fibers are bimeromorphic to $F$. 

Step I: we will prove that $X_t$ is bimeromorphic to $F$ for general $t\in \Delta$.

Put \(n:=\dim F\), and set
\[
Y:=\mathcal X\times_{\Delta}(F\times\Delta),\qquad
\mathcal C:=\mathcal C_n(Y/\Delta),
\]
with natural projection \(\mu:\mathcal C\to\Delta\).
Choose \(t\) such that \(X_t\) is bimeromorphic to \(F\). Since \(X_t\) is
Fujiki, then \(F\) is also Fujiki. Hence
\(F\times\Delta\to\Delta\), and therefore \(Y\to\Delta\), are Fujiki
morphisms. By the properness theorem for relative cycle spaces
\cite[Theorem~4.5 and Proposition~4.8]{Fu78}, the restriction of \(\mu\) to
each irreducible component of \(\mathcal C\) is proper.

For every \(t\) such that \(X_t\) is bimeromorphic to \(F\), choose the
reduced graph \(\Gamma_t\subset X_t\times F\) of a bimeromorphic map
\(X_t\dashrightarrow F\). The Barlet space has at most countably many
irreducible components \cite{Ba75,BM19}. Hence there exist an irreducible
component \(C\subset\mathcal C\) and an uncountable subset \(T'\subset\Delta\)
such that \([\Gamma_t]\in C\) for every \(t\in T'\) and $\Gamma_t$ is a graph of a bimeromorphic map. Since \(\mu|_C\) is
proper, Remmert's proper mapping theorem  implies that \(\mu(C)\) is an analytic subset.
As it contains the uncountable set \(T'\), we have
\[
\mu|_C:C\longrightarrow\Delta
\]
surjective.

Let
\[
C^\circ:=C\cap\mathcal C_n^*(Y/\Delta),
\]
where \(\mathcal C_n^*(Y/\Delta)\) denotes the Zariski-open locus of reduced
irreducible cycles; see \cite[Proposition~4.7.2]{BM19}. This is a nonempty
dense Zariski open subset of \(C\), since it contains the points
\([\Gamma_t]\) for $t\in T'$.

For \(c\in C\), let \(\gamma_c\) denote the associated \(n\)-cycle in
\(Y_{\mu(c)}=X_{\mu(c)}\times F\). The fundamental homology class of cycles is
locally constant on a connected component of the Barlet space
\cite{Ba75,BM19}. Thus all \(\gamma_c\), \(c\in C\), have the same class in
\(H_{2n}(Y,\mathbb Z)\). Let
\[
p_{\mathcal X}:Y\to\mathcal X,\qquad p_F:Y\to F
\]
be the projections. Since \(\pi:\mathcal X\to\Delta\) is proper and smooth,
its fibers are homologous. Comparing with any graph \(\Gamma_t\in C\), we get
\[
(p_{\mathcal X})_*[\gamma_c]=[X_{\mu(c)}],
\qquad
(p_F)_*[\gamma_c]=[F].
\]
Hence, if \(c\in C^\circ\) and \(\gamma_c=[Z_c]\), both projections
\[
Z_c\longrightarrow X_{\mu(c)},\qquad Z_c\longrightarrow F
\]
are proper, dominant, and generically of degree one. They are therefore
modifications, and \(Z_c\) is the closure of the graph of a bimeromorphic map
$
X_{\mu(c)}\dashrightarrow F.
$

Put \(B:=C\setminus C^\circ\). Since \(C^\circ\) is a nonempty
Zariski-open subset of the irreducible space \(C\), \(B\) is a proper
analytic subset of \(C\). Let
\[
r:=\dim C-1.
\] Then $\dim B\leq r.$
Since \(\mu:C\to\Delta\) is proper and surjective, the fiber-dimension
theorem yields a proper analytic subset \(E_C\subset\Delta\) such that
\[
\dim C_t=r
\qquad\text{for every }t\in\Delta\setminus E_C.
\]
Applying the
fiber-dimension theorem to \(B\to\Delta\), we obtain a proper analytic
subset \(E_B\subset\Delta\) such that
\[
\dim B_t\le r-1
\qquad\text{for every }t\in\Delta\setminus E_B.
\]
For \(E:=E_C\cup E_B\) and \(t\in\Delta\setminus E\), we have
\[
\dim C_t=r>\dim B_t.
\]
Consequently \(C_t\not\subset B\), equivalently
\(C_t\cap C^\circ\neq\varnothing\). Choosing
\(c\in C_t\cap C^\circ\), the cycle corresponding to \(c\) is the graph
of a bimeromorphic map \(X_t\dashrightarrow F\). Hence \(X_t\) is
bimeromorphic to \(F\). Since \(E\) is a proper analytic subset of the
disc \(\Delta\), it is discrete.

Step II: now we can assume that $X_t$ is bimeromorphic map for $t\ne 0$ and construct a bimeromorphic map between total space under base change after shrink base. 

Fix \(t_0\in E\). After shrinking the disc, assume that \(t_0=0\) and
\(E\cap\Delta=\{0\}\). Choose
\[
c_0\in\mu^{-1}(0)\cap
\overline{C^\circ\cap\mu^{-1}(\Delta\setminus\{0\})}.
\]
By analytic curve selection \cite[Lemma 5.1]{Ma16}, after shrinking once more there exist a disc
\(\Delta'\), a finite surjective morphism
\[
\nu:\Delta'\longrightarrow\Delta,\qquad \nu(0')=0,
\]
and a holomorphic map \(\eta:\Delta'\to C\) such that
\[
\eta(0')=c_0,\qquad \mu\circ\eta=\nu,
\]
and \(\eta(s)\in C^\circ\) for \(s\neq0'\).

Set
\[
\mathcal X':=\mathcal X\times_\Delta\Delta',
\qquad
\mathcal Y':=F\times\Delta'.
\]
By the universal-family property of the Barlet space
\cite[Lemma~3.1]{Fu78/79}, the family of cycles \(\eta\) has an analytic
support
\[
\mathscr U:=
\{(s,y)\in\Delta'\times_\Delta Y\mid y\in|\eta(s)|\}
\subset \mathcal X'\times_{\Delta'}\mathcal Y',
\]
proper over \(\Delta'\). Let \(\Gamma\) be the closure of the unique
irreducible component of \(\mathscr U_{\rm red}|_{\Delta'\setminus\{0'\}}\)
dominating \(\Delta'\setminus\{0'\}\), and let
\(\widehat\Gamma\to\Gamma\) be its normalization. For \(s\neq0'\), the fiber
\(\Gamma_s\) is the graph of a bimeromorphic map
\[
\mathcal X'_s\dashrightarrow\mathcal Y'_s\simeq F.
\]
Therefore the natural projections
\[
p:\widehat\Gamma\longrightarrow\mathcal X',
\qquad
q:\widehat\Gamma\longrightarrow\mathcal Y'
\]
are proper and generically of degree one. Since \(\mathcal X'\) and
\(\mathcal Y'\) are smooth and irreducible, \(p\) and \(q\) are
modifications. Hence
\[
\Phi:=q\circ p^{-1}:\mathcal X'\dashrightarrow
\mathcal Y'=F\times\Delta'
\]
is a bimeromorphic map over \(\Delta'\).

Step III: we will use the result of specialization of bimeromorphic map to conclude $X_0$ is bimeromorphic to $F$.

Applying the Proposition \ref{fiberwise bimeromorphic}
 to
\[
\mathcal X'\dashrightarrow F\times\Delta'
\]
at \(0'\in\Delta'\), with non-uniruled component \(F\times\{0'\}\), gives an
irreducible component of \(\mathcal X'_{0'}\) bimeromorphic to \(F\). Since
\[
\mathcal X'_{0'}\simeq X_{t_0}
\]
is smooth and connected, it is irreducible. Hence \(X_{t_0}\) is
bimeromorphic to \(F\). As \(t_0\in E\) was arbitrary, every fiber \(X_t\)
is bimeromorphic to \(F\).
\end{proof}

On a smooth real $2n$ dimensional manifold \(M\), a \emph{symplectic form} is a real \(2\)-form
$
\omega\in\Omega^2(M)
$
satisfying:
$
d\omega=0
$
and
$
\omega^n
$
is nowhere zero. 
A path of symplectic forms is a smooth family
\[
\{\omega_s\}_{s\in[0,1]}\subset \Omega^2(M)
\]
such that for every \(s\),
each \(\omega_s\) is a symplectic form. 
Two symplectic forms \(\omega_0,\omega_1\) are said to belong to the same \emph{symplectic deformation class} if there exists such a path connecting them:
\[
\omega_{s=0}=\omega_0,\qquad \omega_{s=1}=\omega_1.
\]

Let \(X,Y\) be compact K\"ahler manifolds. If there exist symplectic forms
\[
\alpha\in\Omega^2(X),\qquad \beta\in\Omega^2(Y),
\]
and a diffeomorphism \(\psi:X\to Y\) such that
\[
\psi^*\beta=\alpha,
\]
and \(\alpha,\beta\) belong respectively to the symplectic deformation classes of some K\"ahler forms on \(X,Y\), then \(X,Y\) are called \emph{symplectically equivalent}.

\begin{theo}\label{bimeromorphic ridity}
Let $\pi:\mathcal{X}\rightarrow \Delta$ be a smooth family. Assume that $X_0$ is K\"ahler and $X_t$ is bimeromorphic to a fixed compact complex manifold $F$ for $t\ne 0$. Then either $X_0$ is uniruled or $X_0$ is bimeromorphic to $F$.
\end{theo}
\begin{proof}
Assume that $X_0$ is not uniruled. By the Kodaira--Spencer stability theorem, after shrinking $\Delta$
we may choose a $C^\infty$ family of K\"ahler forms $\omega_s$ on $X_s$.
Fix $t\in\Delta$, and choose an Ehresmann trivialization along the
segment $[0,1]$,
\[
\Phi_\lambda:X_0\xrightarrow{\simeq}X_{\lambda t},
\qquad \Phi_0=\operatorname{id}_{X_0}.
\]
Then
\[
\alpha_\lambda:=\Phi_\lambda^*\omega_{\lambda t}
\qquad (0\leq\lambda\leq1)
\]
is a path of symplectic forms on $X_0$ starting at the K\"ahler form
$\omega_0$. Hence $\alpha_1$ lies in the deformation class of a
K\"ahler form on $X_0$. Since $\omega_t$ is K\"ahler on $X_t$ and
\[
\Phi_1^*\omega_t=\alpha_1,
\]
the manifolds $X_0$ and $X_t$ are symplectically equivalent. Consequently, if $X_t$ is uniruled, then
$X_0$ is uniruled by \cite[Theorem~0.2]{Vo08}. This is a contradiction. Therefore, for $t\ne 0$, $X_t$ is non-uniruled.

Since $F$ is bimeromorphic to the K\"ahler manifold $X_t$, it belongs
to Fujiki class $\mathcal{C}$. Thus one can choose a proper
modification
\[
  \tau\colon \widetilde F\longrightarrow F
\]
with $\widetilde F$ a compact K\"ahler manifold by
\cite{Va84}. The morphism
\[
  \mathcal X\times_\Delta(\widetilde F\times\Delta)
  \longrightarrow\Delta
\]
is smooth with K\"ahler fibers. After shrinking $\Delta$, every irreducible component of
its relative Barlet space is proper over $\Delta$ by Proposition \ref{local properness}.
Since the induced morphism
\[
  \mathcal X\times_\Delta(\widetilde F\times\Delta)
  \longrightarrow
  \mathcal X\times_\Delta(F\times\Delta)
\]
is proper and surjective, Lemma \ref{surjective properness}
shows that every irreducible
component of
\[
  \mathcal C_n\bigl(\mathcal X\times_\Delta(F\times\Delta)/\Delta\bigr)
\]
is proper over $\Delta$ where $n=\dim F$.

We may now apply the graph-specialization argument of Steps~I--II in
the proof of Theorem \ref{specialization bimeromorphic}. Thus, after a finite base change
$\Delta'\to\Delta$, there is a bimeromorphic map over $\Delta'$
\[
  \mathcal X\times_\Delta\Delta'
  \dashrightarrow F\times\Delta'.
\]
Finally, Proposition \ref{fiberwise bimeromorphic} implies that  $X_0$ is
bimeromorphic to $F$.
\end{proof}

\end{document}